\documentclass[11pt]{amsart}
\usepackage{amsmath,amssymb,amsthm}
\usepackage{mathtools}
\usepackage{booktabs}
\usepackage[hyphens]{url}
\usepackage{hyperref}
\hypersetup{hidelinks}
\newtheorem{theorem}{Theorem}
\newtheorem{lemma}{Lemma}[section]
\newtheorem{proposition}[lemma]{Proposition}

\newtheorem{conjecture}[lemma]{Conjecture}
\theoremstyle{remark}
\newtheorem{remark}[lemma]{Remark}

\newcommand{\R}{\mathbb{R}}
\newcommand{\N}{\mathbb{N}}
\newcommand{\ip}[2]{\langle #1,#2\rangle}
\newcommand{\Pt}{\mathcal{P}_2}
\newcommand{\Ptp}{\mathcal{P}_2^{+}}
\newcommand{\had}{\circ}
\DeclareMathOperator{\Gram}{Gram}

\title[A Cauchy--Schwarz inequality for real powers]{A Cauchy--Schwarz inequality for real powers:\texorpdfstring{\\}{} proof, equality cases and weighted forms}
\author{Pragyaan Gaur}
\email{pragyaangaur12@gmail.com}
\date{October 9, 2026}

\begin{document}

\begin{abstract}
For vectors $v,w$ with nonnegative entries and a real number $p$, let $v^p$ denote the vector of $p$-th powers of the entries of $v$. Johnston, Plosker, Torrance and Varona proved that $\|v^p\|\,\|w^p\|-\ip{v^p}{w^p}\le\|v\|^p\|w\|^p-\ip{v}{w}^p$ for every positive integer $p$, showed that it fails for $1<p<2$, and conjectured that it holds for every real $p\ge2$. We prove this conjecture. Both sides of the inequality are values of the functional $\sqrt{m_{11}m_{22}}-m_{12}$ on $2\times2$ matrices, and this functional is monotone for the Loewner order. The inequality then follows from the superadditivity of entrywise powers of $2\times2$ positive semidefinite matrices. We then determine all cases of equality. For $p>2$, equality holds exactly when $v$ and $w$ are linearly dependent or each has at most one nonzero entry, and for $p=2$ there is one further family. We also show that the weighted form of the inequality holds for all nonnegative vectors exactly when every product $\omega_i\omega_j$ of two different weights is at least $1$, for every $p\ge2$. Finally we record the corresponding Loewner inequality for Gram matrices of more than two vectors. The inequality, its equality cases and the weighted characterisation are formalised in the Lean~4 proof assistant with the Mathlib library. Johnston and Sababheh have independently and concurrently proved the conjecture and found the equality cases. The weighted characterisation and the formal proof do not appear in their work.
\end{abstract}

\maketitle

\section{Introduction}

For $v,w\in\R^n$, the Cauchy--Schwarz inequality states that $\ip vw\le\|v\|\,\|w\|$, where $\|\cdot\|$ and $\ip\cdot\cdot$ are the Euclidean norm and inner product. Johnston~\cite{Joh18} and Johnston and MacLean~\cite{JM19} found the following strengthening while studying pairwise completely positive matrices. For all $v,w\in\R^n$,
\begin{equation}\label{eq:JM}
\|v^2\|\,\|w^2\|-\ip{v^2}{w^2}\le\|v\|^2\|w\|^2-\ip vw^2,
\end{equation}
where $v^2$ is the vector of squares of the entries of $v$. The right-hand side is the squared area of the parallelogram spanned by $v$ and $w$. The left-hand side is nonnegative by the Cauchy--Schwarz inequality, so~\eqref{eq:JM} gives a lower bound for that area.

Johnston, Plosker, Torrance and Varona~\cite{JPTV} gave three new proofs of~\eqref{eq:JM} and asked which other exponents can replace the exponent $2$. For a vector $v$ with nonnegative entries and a real number $p>0$, write $v^p=(v_1^p,\dots,v_n^p)$, with $0^p=0$. They proved that
\begin{equation}\label{eq:main}
\|v^p\|\,\|w^p\|-\ip{v^p}{w^p}\le\|v\|^p\|w\|^p-\ip vw^p
\end{equation}
holds for every positive integer $p$ \cite[Corollaries~3.4 and~3.6]{JPTV}. They showed that it fails for some vectors whenever $0<p<1$ or $1<p<2$ \cite[Section~5 and Example~1]{JPTV}, and they tested the remaining case numerically on more than $10^{10}$ randomly generated vectors with $2\le n\le10$ and non-integer $p\in(2,10)$. They stated the following conjecture.

\begin{conjecture}[{\cite[Conjecture~5.1]{JPTV}}]\label{conj:JPTV}
Let $p\ge2$ be a real number. For any pair of vectors $v,w\in\R^n_{>0}$, inequality~\eqref{eq:main} holds.
\end{conjecture}

Our first result proves the conjecture.

\begin{theorem}\label{thm:main}
Let $p\ge2$ be real and let $v,w\in[0,\infty)^n$. Then inequality~\eqref{eq:main} holds.
\end{theorem}

Together with the results of~\cite{JPTV}, Theorem~\ref{thm:main} shows that~\eqref{eq:main} holds for all nonnegative vectors exactly when $p=1$ or $p\ge2$. The proof rests on two facts. The first is that both sides of~\eqref{eq:main} are values of the functional $\Phi(M)=\sqrt{m_{11}m_{22}}-m_{12}$ on $2\times2$ symmetric matrices, and that $\Phi$ is monotone for the Loewner order (Lemma~\ref{lem:phi}). The second is that $(A+B)^{\had p}-A^{\had p}-B^{\had p}$ is positive semidefinite for $2\times2$ positive semidefinite matrices $A,B$ with nonnegative entries and $p\ge2$, where $A^{\had p}$ is the entrywise power (Lemma~\ref{lem:super}). The second fact is the case $n=2$ of a theorem of Guillot, Khare and Rajaratnam~\cite[Theorem~5.1]{GKR15}, and we include a short proof. In this language Theorem~\ref{thm:main} is the image under $\Phi$ of the Loewner inequality
\begin{equation}\label{eq:gram}
\Gram(v,w)^{\had p}\succeq\Gram(v^p,w^p),
\end{equation}
where $\Gram(v,w)$ is the $2\times2$ Gram matrix of $v$ and $w$.

The second result determines the cases of equality. The answer depends on whether $p=2$. Note that two nonnegative vectors are linearly dependent exactly when $v_iw_j=v_jw_i$ for all $i,j$.

\begin{theorem}\label{thm:eq}
Let $p>2$ be real and let $v,w\in[0,\infty)^n$. Equality holds in~\eqref{eq:main} if and only if $v$ and $w$ are linearly dependent, or each of $v$ and $w$ has at most one nonzero entry.
\end{theorem}

\begin{theorem}\label{thm:eq2}
Let $v,w\in[0,\infty)^n$. Equality holds in~\eqref{eq:JM} if and only if $v$ and $w$ are linearly dependent, or there are indices $i\ne j$ such that $v_k=w_k=0$ for every $k\notin\{i,j\}$ and $v_iw_i=v_jw_j$.
\end{theorem}

For example $v=(1,2)$ and $w=(4,2)$ give equality in~\eqref{eq:main} for $p=2$ and a strict inequality for every $p>2$. Theorem~\ref{thm:eq2} includes the case where $v$ and $w$ have single nonzero entries in different places, so for every $p\ge2$ the equality set contains the equality set for $p>2$.

The third result concerns weights. For $\omega\in(0,\infty)^n$ put $\ip xy_\omega=\sum_i\omega_ix_iy_i$ and $\|x\|_\omega=\ip xx_\omega^{1/2}$. The weighted form of~\eqref{eq:main} is
\begin{equation}\label{eq:weighted}
\|v^p\|_\omega\|w^p\|_\omega-\ip{v^p}{w^p}_\omega\le\|v\|_\omega^p\|w\|_\omega^p-\ip vw_\omega^p .
\end{equation}

\begin{theorem}\label{thm:weighted}
Let $p\ge2$ be real and let $\omega\in(0,\infty)^n$. Inequality~\eqref{eq:weighted} holds for all $v,w\in[0,\infty)^n$ if and only if $\omega_i\omega_j\ge1$ for all $i\ne j$.
\end{theorem}

The condition does not depend on $p$. At most one weight can be smaller than $1$, and that weight can be arbitrarily small provided all the other weights are large enough. If every weight is a positive integer, then~\eqref{eq:weighted} is~\eqref{eq:main} for the vectors in which coordinate $i$ is repeated $\omega_i$ times, so Theorem~\ref{thm:weighted} is a statement about how far that repetition can be pushed to fractional multiplicities. Remark~\ref{rem:otherweights} compares~\eqref{eq:weighted} with the version in which the weights are raised to the power $p$ on the left-hand side, which holds for all weights.

Section~\ref{sec:more} applies the same argument to families of $k$ vectors and obtains $\Gram(v^{(1)},\dots,v^{(k)})^{\had p}\succeq\Gram\bigl((v^{(1)})^p,\dots,(v^{(k)})^p\bigr)$ for $p\in\N\cup[k,\infty)$, a range that cannot be enlarged.

\subsection*{Concurrent work} Johnston and Sababheh~\cite{JS} have independently proved Conjecture~\ref{conj:JPTV}. A first version of the present paper was archived on 8 October 2026~\cite{Zen}, the day their preprint was submitted. Their proof also rests on the superadditivity theorem of~\cite{GKR15}. Their equality cases \cite[Theorem~4.2]{JS} agree with Theorems~\ref{thm:eq} and~\ref{thm:eq2}, and their inequality for several vectors \cite[Theorem~3.1]{JS} is equivalent to Proposition~\ref{prop:gram}. They also prove a quantitative lower bound for the gap \cite[Theorem~4.1]{JS} and a sharp upper bound for it \cite[Theorem~5.3]{JS}, which settles a second question from~\cite{JPTV}. The present paper differs in three ways. The reduction goes through the monotone functional $\Phi$ of Lemma~\ref{lem:phi}, and the equality cases are obtained from a strict form of the Cauchy--Schwarz inequality for integrals (Lemma~\ref{lem:strict}). The weighted characterisation in Theorem~\ref{thm:weighted} is new. The main results are verified in Lean~4.

Theorems~\ref{thm:main}, \ref{thm:eq}, \ref{thm:eq2} and~\ref{thm:weighted}, together with Lemmas~\ref{lem:super} and~\ref{lem:strict}, are formalised in Lean~4 with Mathlib, as described in Section~\ref{sec:lean}. The development is public at \url{https://github.com/pragyaangaur/Real-Power-Cauchy-Schwarz}.

\section{Two lemmas on $2\times2$ matrices}\label{sec:lemmas}

Let $\Pt$ be the set of real symmetric positive semidefinite $2\times2$ matrices and let $\Ptp$ be the set of matrices in $\Pt$ with nonnegative entries. A real symmetric matrix $M=\begin{psmallmatrix}a&c\\c&b\end{psmallmatrix}$ lies in $\Pt$ exactly when $a\ge0$, $b\ge0$ and $c^2\le ab$. We write $M\preceq N$ when $N-M\in\Pt$. For $p>0$ and $M$ with nonnegative entries, $M^{\had p}$ is the matrix of $p$-th powers of the entries.

\subsection{The defect functional}
For a real symmetric $M=\begin{psmallmatrix}a&c\\c&b\end{psmallmatrix}$ with $a,b\ge0$ we define
\[
\Phi(M)=\sqrt{ab}-c .
\]
For $s>0$ let $u_s=(s^{1/2},-s^{-1/2})$, so that $u_s^{\mathsf T}Mu_s=sa+s^{-1}b-2c$.

\begin{lemma}\label{lem:phi}
Let $M=\begin{psmallmatrix}a&c\\c&b\end{psmallmatrix}$ be real symmetric with $a,b\ge0$.
\begin{enumerate}
\item $\Phi(M)=\inf_{s>0}\tfrac12u_s^{\mathsf T}Mu_s$. If $a,b>0$, the infimum is attained at $s=\sqrt{b/a}$ and nowhere else.
\item If $M\preceq N$, then $\Phi(M)\le\Phi(N)$.
\item If $M\in\Pt$, then $\Phi(M)\ge0$.
\end{enumerate}
\end{lemma}

\begin{proof}
By the inequality of arithmetic and geometric means, $sa+s^{-1}b\ge2\sqrt{ab}$ for $s>0$. If $a,b>0$, equality holds exactly when $s=\sqrt{b/a}$. If $a=0$, then $sa+s^{-1}b=s^{-1}b$ tends to $0$ as $s\to\infty$, and the case $b=0$ is symmetric. This proves part~(1). For part~(2), the diagonal of $N$ is at least the diagonal of $M$, so $\Phi(N)$ is defined, and $u_s^{\mathsf T}Mu_s\le u_s^{\mathsf T}Nu_s$ for every $s$. Taking the infimum gives the claim. Part~(3) is the inequality $c\le|c|\le\sqrt{ab}$.
\end{proof}

\subsection{Superadditivity of entrywise powers}
For $p\ge1$ and $x,y\ge0$ put $g_p(x,y)=(x+y)^p-x^p-y^p$. This is nonnegative, and for $A=\begin{psmallmatrix}a_1&c_1\\c_1&b_1\end{psmallmatrix}$ and $B=\begin{psmallmatrix}a_2&c_2\\c_2&b_2\end{psmallmatrix}$ with nonnegative entries,
\begin{equation}\label{eq:Gmatrix}
(A+B)^{\had p}-A^{\had p}-B^{\had p}=\begin{pmatrix}g_p(a_1,a_2)&g_p(c_1,c_2)\\g_p(c_1,c_2)&g_p(b_1,b_2)\end{pmatrix}.
\end{equation}
For $p\ge2$ and $x,y\ge0$ we use the integral formula
\begin{equation}\label{eq:integral}
g_p(x,y)=p(p-1)\,xy\int_0^1\!\!\int_0^1(sx+ty)^{p-2}\,ds\,dt ,
\end{equation}
with the convention $0^0=1$. It follows from the fundamental theorem of calculus, since $g_p(x,y)=py\int_0^1\bigl((x+ty)^{p-1}-(ty)^{p-1}\bigr)\,dt$ and $(x+ty)^{p-1}-(ty)^{p-1}=(p-1)x\int_0^1(sx+ty)^{p-2}\,ds$.

\begin{lemma}[Guillot, Khare and Rajaratnam]\label{lem:super}
Let $p\ge2$ and $A,B\in\Ptp$. Then $(A+B)^{\had p}\succeq A^{\had p}+B^{\had p}$.
\end{lemma}

This is the case $n=2$ of~\cite[Theorem~5.1]{GKR15}, which shows that $x\mapsto x^\alpha$ acts superadditively on $n\times n$ positive semidefinite matrices with nonnegative entries exactly when $\alpha\in\N\cup[n,\infty)$. It belongs to a line of work that starts with FitzGerald and Horn~\cite{FH}, who showed that $A^{\had\alpha}$ is positive semidefinite for every $n\times n$ positive semidefinite $A$ with nonnegative entries exactly when $\alpha\in\N\cup[n-2,\infty)$. We give a direct proof.

\begin{proof}
Write $A$ and $B$ as above. By~\eqref{eq:Gmatrix} we must show $g_p(c_1,c_2)^2\le g_p(a_1,a_2)\,g_p(b_1,b_2)$. Both factors on the right are nonnegative, so we may assume $c_1,c_2>0$, because otherwise the left side is $0$. Then $a_i,b_i>0$, because $0<c_i^2\le a_ib_i$. For $s,t\ge0$ we have
\begin{equation}\label{eq:pointwise}
(sc_1+tc_2)^2\le(sa_1+ta_2)(sb_1+tb_2),
\end{equation}
since $c_1^2\le a_1b_1$, $c_2^2\le a_2b_2$ and $2c_1c_2\le2\sqrt{a_1b_2\cdot a_2b_1}\le a_1b_2+a_2b_1$. Write $K_x(s,t)=(sx_1+tx_2)^{p-2}$. Since $p-2\ge0$, \eqref{eq:pointwise} gives $K_c\le(K_aK_b)^{1/2}$. Also $c_1c_2\le(a_1a_2)^{1/2}(b_1b_2)^{1/2}$. By~\eqref{eq:integral} and the Cauchy--Schwarz inequality for integrals over $[0,1]^2$,
\begin{align*}
g_p(c_1,c_2)&\le p(p-1)(a_1a_2)^{1/2}(b_1b_2)^{1/2}\iint(K_aK_b)^{1/2}\\
&\le\Bigl(p(p-1)a_1a_2\iint K_a\Bigr)^{1/2}\Bigl(p(p-1)b_1b_2\iint K_b\Bigr)^{1/2},
\end{align*}
and the right-hand side is $(g_p(a_1,a_2)\,g_p(b_1,b_2))^{1/2}$.
\end{proof}

We also need a strict form of the same estimate.

\begin{lemma}\label{lem:strict}
Let $p>2$. Let $a_i,b_i,c_i>0$ for $i=1,2$, with $c_i^2\le a_ib_i$ and $a_1b_2\ne a_2b_1$. Then $g_p(c_1,c_2)^2<g_p(a_1,a_2)\,g_p(b_1,b_2)$.
\end{lemma}

\begin{proof}
Since $a_1b_2\ne a_2b_1$, the inequality of arithmetic and geometric means is strict, so $2c_1c_2<a_1b_2+a_2b_1$. Hence~\eqref{eq:pointwise} is strict whenever $s,t>0$. As $p-2>0$, this gives $K_c<(K_aK_b)^{1/2}$ on $(0,1]^2$. Both functions are continuous on $[0,1]^2$, so $\iint K_c<\iint(K_aK_b)^{1/2}$, and the first inequality in the proof of Lemma~\ref{lem:super} becomes strict.
\end{proof}

\begin{lemma}\label{lem:gpos}
Let $p>1$ and $x,y\ge0$. Then $g_p(x,y)>0$ if and only if $x>0$ and $y>0$.
\end{lemma}

\begin{proof}
If $x=0$ or $y=0$ then $g_p(x,y)=0$. If $x,y>0$ then $x^{p-1}<(x+y)^{p-1}$ and $y^{p-1}<(x+y)^{p-1}$, so $x^p+y^p<(x+y)^{p-1}(x+y)$.
\end{proof}

\section{Proof of Theorem~\ref{thm:main}}\label{sec:proof}

Let $v,w\in[0,\infty)^n$. For each $i$ let
\[
A_i=\begin{pmatrix}v_i^2&v_iw_i\\v_iw_i&w_i^2\end{pmatrix}\in\Ptp .
\]
Then $\sum_iA_i=\Gram(v,w)$ and $A_i^{\had p}=\begin{psmallmatrix}v_i^{2p}&(v_iw_i)^p\\(v_iw_i)^p&w_i^{2p}\end{psmallmatrix}$, so that
\[
S_p:=\sum_iA_i^{\had p}=\Gram(v^p,w^p),\qquad T_p:=\Bigl(\sum_iA_i\Bigr)^{\had p}=\Gram(v,w)^{\had p}.
\]
A direct computation gives
\begin{equation}\label{eq:phis}
\Phi(S_p)=\|v^p\|\,\|w^p\|-\ip{v^p}{w^p},\qquad\Phi(T_p)=\|v\|^p\|w\|^p-\ip vw^p .
\end{equation}
Sums of matrices in $\Ptp$ lie in $\Ptp$. Applying Lemma~\ref{lem:super} to $A_1+\dots+A_{k-1}$ and $A_k$ for $k=2,\dots,n$ and adding the results gives
\begin{equation}\label{eq:telescope}
T_p-S_p=\sum_{k=2}^nD_k,\qquad D_k=(A_1+\dots+A_k)^{\had p}-(A_1+\dots+A_{k-1})^{\had p}-A_k^{\had p}\in\Pt .
\end{equation}
Thus $S_p\preceq T_p$, which is~\eqref{eq:gram}, and Lemma~\ref{lem:phi}(2) together with~\eqref{eq:phis} gives~\eqref{eq:main}. \qed

\begin{remark}
The informal proof posted on Principia Math for this problem reaches~\eqref{eq:main} from $S_p\preceq T_p$ by normalising $\|v\|=\|w\|=1$ and applying the Cauchy--Schwarz inequality to $(\sqrt a,\sqrt{1-a})$ and $(\sqrt b,\sqrt{1-b})$. Lemma~\ref{lem:phi} replaces that step, and its part~(1) is what makes the equality cases accessible. The restriction $p\ge2$ enters only through Lemma~\ref{lem:super}. For $1<p<2$ the conclusion of Lemma~\ref{lem:super} fails, and so does~\eqref{eq:main} by~\cite[Example~1]{JPTV}.
\end{remark}

\section{The cases of equality}\label{sec:equality}

The following lemma turns equality in~\eqref{eq:main} into a condition on every pair of coordinates.

\begin{lemma}\label{lem:pair}
Let $p\ge2$, let $v,w\in[0,\infty)^n$ be nonzero, and suppose equality holds in~\eqref{eq:main}. Then for all $i\ne j$,
\begin{align}
g_p(v_iw_i,v_jw_j)^2&=g_p(v_i^2,v_j^2)\,g_p(w_i^2,w_j^2),\label{eq:pairdet}\\
\|w\|^{2p}g_p(v_i^2,v_j^2)&=\|v\|^{2p}g_p(w_i^2,w_j^2).\label{eq:pairdiag}
\end{align}
\end{lemma}

\begin{proof}
Use the notation of Section~\ref{sec:proof} and put $E=T_p-S_p\in\Pt$. The diagonal entries of $T_p$ are $\|v\|^{2p}$ and $\|w\|^{2p}$, which are positive. Let $s^*=\|w\|^p/\|v\|^p$. By Lemma~\ref{lem:phi}(1),
\[
\Phi(S_p)\le\tfrac12u_{s^*}^{\mathsf T}S_pu_{s^*}=\tfrac12u_{s^*}^{\mathsf T}T_pu_{s^*}-\tfrac12u_{s^*}^{\mathsf T}Eu_{s^*}=\Phi(T_p)-\tfrac12u_{s^*}^{\mathsf T}Eu_{s^*}.
\]
Since $\Phi(S_p)=\Phi(T_p)$ and $E\succeq0$, we get $u_{s^*}^{\mathsf T}Eu_{s^*}=0$. The vector $u=(\|w\|^p,-\|v\|^p)$ is a positive multiple of $u_{s^*}$, so $u^{\mathsf T}Eu=0$.

Now fix $i\ne j$ and order the coordinates so that $i$ and $j$ come first. The sum in~\eqref{eq:telescope} does not depend on the order, and its first term is $D_2=(A_i+A_j)^{\had p}-A_i^{\had p}-A_j^{\had p}$. All the terms are positive semidefinite and $u^{\mathsf T}Eu=0$, so $u^{\mathsf T}D_2u=0$. A positive semidefinite matrix $X$ with $u^{\mathsf T}Xu=0$ satisfies $Xu=0$. Write $X=D_2=\begin{psmallmatrix}x_{11}&x_{12}\\x_{12}&x_{22}\end{psmallmatrix}$. Since both coordinates of $u$ are nonzero, $Xu=0$ gives $\det X=0$, and also $x_{11}u_1^2=-x_{12}u_1u_2=x_{22}u_2^2$. By~\eqref{eq:Gmatrix}, $x_{11}=g_p(v_i^2,v_j^2)$, $x_{22}=g_p(w_i^2,w_j^2)$ and $x_{12}=g_p(v_iw_i,v_jw_j)$. Since $u_1^2=\|w\|^{2p}$ and $u_2^2=\|v\|^{2p}$, these two identities are~\eqref{eq:pairdet} and~\eqref{eq:pairdiag}.
\end{proof}

\begin{proof}[Proof of Theorem~\ref{thm:eq}]
Suppose first that $v$ and $w$ are linearly dependent. If $v=0$ both sides of~\eqref{eq:main} vanish. Otherwise $w=\lambda v$ with $\lambda\ge0$, and both sides equal $0$, because the left side is $\lambda^p\|v^p\|^2-\lambda^p\|v^p\|^2$ and the right side is $\lambda^p\|v\|^{2p}-\lambda^p\|v\|^{2p}$. Suppose next that $v=\alpha e_i$ and $w=\beta e_j$ with $i\ne j$. Then both sides equal $\alpha^p\beta^p$. The remaining cases, where one of the two vectors is zero or $i=j$, are linearly dependent.

Conversely, suppose equality holds. If $v=0$ or $w=0$ the vectors are dependent, so let both be nonzero. By~\eqref{eq:pairdiag} and Lemma~\ref{lem:gpos}, for every $i\ne j$,
\begin{equation}\label{eq:samezero}
v_iv_j>0\iff w_iw_j>0 .
\end{equation}
Next let $i\ne j$ with $v_iv_j>0$, so that $v_i,v_j,w_i,w_j>0$. If $v_iw_j\ne v_jw_i$, then $v_i^2w_j^2\ne v_j^2w_i^2$, and Lemma~\ref{lem:strict} with $a=(v_i^2,v_j^2)$, $b=(w_i^2,w_j^2)$ and $c=(v_iw_i,v_jw_j)$ contradicts~\eqref{eq:pairdet}. Hence
\begin{equation}\label{eq:proportional}
v_iv_j>0\implies v_iw_j=v_jw_i .
\end{equation}
If $v_iv_j=0$ and $w_iw_j=0$ for all $i\ne j$, each vector has at most one nonzero entry and we are done. Otherwise, by~\eqref{eq:samezero} there are $i_0\ne j_0$ with $v_{i_0}v_{j_0}>0$ and $w_{i_0}w_{j_0}>0$. We claim that $v_{i_0}w_k=v_kw_{i_0}$ for every $k$. This is clear for $k=i_0$. If $k\ne i_0$ and $v_k>0$ it is~\eqref{eq:proportional}. If $k\ne i_0$ and $v_k=0$, then $w_{i_0}w_k=0$ by~\eqref{eq:samezero}, so $w_k=0$ and both sides vanish. Hence $w=(w_{i_0}/v_{i_0})\,v$.
\end{proof}

\begin{proof}[Proof of Theorem~\ref{thm:eq2}]
Here $g_2(x,y)=2xy$. Write $V=\|v\|^2$ and $W=\|w\|^2$.

Suppose first that $v$ and $w$ vanish outside $\{i,j\}$ and $v_iw_i=v_jw_j=m$. By the Lagrange identity the right side of~\eqref{eq:JM} is $(v_iw_j-v_jw_i)^2$. Since $v_i^2w_i^2=v_j^2w_j^2$,
\[
(v_i^4+v_j^4)(w_i^4+w_j^4)=(v_i^2w_j^2+v_j^2w_i^2)^2 ,
\]
so the left side of~\eqref{eq:JM} is $v_i^2w_j^2+v_j^2w_i^2-2m^2=(v_iw_j-v_jw_i)^2$, because $2m^2=2v_iw_iv_jw_j$. Linearly dependent vectors give equality by the first part of the proof of Theorem~\ref{thm:eq}, which holds for every $p>0$.

Conversely, suppose equality holds, both vectors are nonzero and they are linearly independent. Choose $i_0,j_0$ with $d:=v_{i_0}w_{j_0}-v_{j_0}w_{i_0}\ne0$, so $i_0\ne j_0$. By~\eqref{eq:pairdiag} with $p=2$ we get $W^2v_k^2v_l^2=V^2w_k^2w_l^2$, so
\begin{equation}\label{eq:p2pair}
W\,v_kv_l=V\,w_kw_l\qquad(k\ne l).
\end{equation}
Let $k\notin\{i_0,j_0\}$. Applying~\eqref{eq:p2pair} to the pairs $(i_0,k)$ and $(j_0,k)$,
\[
W\,v_k\,d=w_{j_0}\cdot Wv_{i_0}v_k-w_{i_0}\cdot Wv_{j_0}v_k=V\,w_k\,(w_{j_0}w_{i_0}-w_{i_0}w_{j_0})=0,
\]
and in the same way $V\,w_k\,d=v_{j_0}\cdot Vw_{i_0}w_k-v_{i_0}\cdot Vw_{j_0}w_k=0$. As $V,W,d\ne0$, we get $v_k=w_k=0$. Then $V=v_{i_0}^2+v_{j_0}^2$ and $W=w_{i_0}^2+w_{j_0}^2$, and~\eqref{eq:p2pair} for the pair $(i_0,j_0)$ can be rewritten as
\[
(v_{i_0}w_{j_0}-v_{j_0}w_{i_0})(v_{i_0}w_{i_0}-v_{j_0}w_{j_0})=0 .
\]
Since the first factor is $d\ne0$, we get $v_{i_0}w_{i_0}=v_{j_0}w_{j_0}$.
\end{proof}

\section{Weights}\label{sec:weights}

\begin{lemma}\label{lem:sup}
Let $t\ge1$, let $\alpha,\gamma,\beta,\delta\ge0$, and let $\varepsilon\le\beta\delta$. Then
\[
\Phi\left(t\begin{pmatrix}\alpha^2&\alpha\gamma\\\alpha\gamma&\gamma^2\end{pmatrix}+t^{-1}\begin{pmatrix}\beta^2&\varepsilon\\\varepsilon&\delta^2\end{pmatrix}\right)\le\bigl(\sqrt{\alpha\delta}-\sqrt{\gamma\beta}\bigr)^2+(\beta\delta-\varepsilon).
\]
\end{lemma}

\begin{proof}
Put $m=t\alpha\gamma+t^{-1}\beta\delta$ and $k=\alpha\delta-\gamma\beta$. One checks that $(t\alpha^2+t^{-1}\beta^2)(t\gamma^2+t^{-1}\delta^2)=m^2+k^2$, so the left side equals
\[
\bigl(\sqrt{m^2+k^2}-m\bigr)+t^{-1}(\beta\delta-\varepsilon).
\]
The second term is at most $\beta\delta-\varepsilon$ because $t\ge1$. The function $m\mapsto\sqrt{m^2+k^2}-m$ is nonincreasing, and $m\ge m_0:=2\sqrt{\alpha\gamma\beta\delta}$ by the inequality of arithmetic and geometric means. Since $m_0^2+k^2=(\alpha\delta+\gamma\beta)^2$, the first term is at most $\alpha\delta+\gamma\beta-m_0=(\sqrt{\alpha\delta}-\sqrt{\gamma\beta})^2$.
\end{proof}

\begin{lemma}\label{lem:twodim}
Let $p\ge2$ and $a,b,c,d\ge0$. Then
\[
\bigl((ad)^{p/2}-(bc)^{p/2}\bigr)^2\le\bigl((a^2+b^2)(c^2+d^2)\bigr)^{p/2}-(ac+bd)^p .
\]
\end{lemma}

\begin{proof}
Put $X=ad$, $Y=bc$, $S=ac+bd$ and $q=p/2\ge1$. By the Lagrange identity $(a^2+b^2)(c^2+d^2)=S^2+(X-Y)^2$, and $S^2\ge4XY$ because $(ac-bd)^2\ge0$. For $q\ge1$ and $\kappa\ge0$ the function $\sigma\mapsto(\sigma+\kappa)^q-\sigma^q$ is nondecreasing on $[0,\infty)$. Taking $\kappa=(X-Y)^2$, the right side is at least
\[
\bigl(4XY+(X-Y)^2\bigr)^q-(4XY)^q=(X+Y)^p-2^p(XY)^{p/2}.
\]
It remains to show $g_p(X,Y)\ge(2^p-2)(XY)^{p/2}=g_p(\sqrt{XY},\sqrt{XY})$. Apply Lemma~\ref{lem:super} to the rank-one matrices $\begin{psmallmatrix}X&\sqrt{XY}\\\sqrt{XY}&Y\end{psmallmatrix}$ and $\begin{psmallmatrix}Y&\sqrt{XY}\\\sqrt{XY}&X\end{psmallmatrix}$. By~\eqref{eq:Gmatrix} this gives $g_p(\sqrt{XY},\sqrt{XY})^2\le g_p(X,Y)\,g_p(Y,X)=g_p(X,Y)^2$.
\end{proof}

\begin{proof}[Proof of Theorem~\ref{thm:weighted}]
Suppose $\omega_i\omega_j<1$ for some $i\ne j$, and take $v=e_i$ and $w=e_j$. The left side of~\eqref{eq:weighted} is $(\omega_i\omega_j)^{1/2}$ and the right side is $(\omega_i\omega_j)^{p/2}$, which is smaller because $0<\omega_i\omega_j<1$ and $p>1$.

For the converse, let $A_i$ be as in Section~\ref{sec:proof}. As in~\eqref{eq:phis}, the two sides of~\eqref{eq:weighted} are $\Phi(N)$ and $\Phi(T)$ with
\[
N=\sum_i\omega_iA_i^{\had p},\qquad T=\Bigl(\sum_i\omega_iA_i\Bigr)^{\had p}.
\]
Note that $\omega_iA_i^{\had p}=\omega_i^{1-p}(\omega_iA_i)^{\had p}$. By Lemma~\ref{lem:phi}(2) it suffices to find a matrix $N'$ with $N\preceq N'$ and $\Phi(N')\le\Phi(T)$.

If $\omega_i\ge1$ for every $i$, then $\omega_i^{1-p}\le1$, and Lemma~\ref{lem:super} gives $N\preceq\sum_i(\omega_iA_i)^{\had p}\preceq T$.

Otherwise some $\omega_k<1$. For $j\ne k$ we have $\omega_j\ge\omega_k^{-1}>1$, so $k$ is unique. Put $\mu=\omega_k^{-1}$ and $t=\mu^{p-1}\ge1$, and let $B=\omega_kA_k$ and $R=\sum_{j\ne k}\omega_jA_j$. Then $\omega_kA_k^{\had p}=tB^{\had p}$. For $j\ne k$ we have $\omega_j^{1-p}\le\mu^{1-p}=t^{-1}$, so by Lemma~\ref{lem:super}
\[
\sum_{j\ne k}\omega_jA_j^{\had p}\preceq t^{-1}\sum_{j\ne k}(\omega_jA_j)^{\had p}\preceq t^{-1}R^{\had p}.
\]
Hence $N\preceq N':=tB^{\had p}+t^{-1}R^{\had p}$. Now write $a=\omega_k^{1/2}v_k$ and $c=\omega_k^{1/2}w_k$, so that $B=\begin{psmallmatrix}a^2&ac\\ac&c^2\end{psmallmatrix}$, and write $R=\begin{psmallmatrix}b^2&e\\e&d^2\end{psmallmatrix}$ with $b,d\ge0$, where $0\le e\le bd$ by the Cauchy--Schwarz inequality. Then
\[
\Phi(T)=\bigl((a^2+b^2)(c^2+d^2)\bigr)^{p/2}-(ac+e)^p .
\]
Lemma~\ref{lem:sup} with $\alpha=a^p$, $\gamma=c^p$, $\beta=b^p$, $\delta=d^p$ and $\varepsilon=e^p\le(bd)^p$ gives
\[
\Phi(N')\le\bigl((ad)^{p/2}-(bc)^{p/2}\bigr)^2+(bd)^p-e^p .
\]
By Lemma~\ref{lem:twodim} the first term is at most $((a^2+b^2)(c^2+d^2))^{p/2}-(ac+bd)^p$. By convexity of $x\mapsto x^p$ we have $(bd)^p-e^p\le(ac+bd)^p-(ac+e)^p$, since $0\le e\le bd$ and $ac\ge0$. Adding the two bounds gives $\Phi(N')\le\Phi(T)$.
\end{proof}

\begin{remark}\label{rem:otherweights}
Another weighted version raises the weights to the power $p$ on the left-hand side. It reads
\[
\Bigl(\sum_i\omega_i^pv_i^{2p}\Bigr)^{1/2}\Bigl(\sum_i\omega_i^pw_i^{2p}\Bigr)^{1/2}-\sum_i\omega_i^p(v_iw_i)^p\le\|v\|_\omega^p\|w\|_\omega^p-\ip vw_\omega^p .
\]
This is Theorem~\ref{thm:main} for the vectors $(\omega_i^{1/2}v_i)_i$ and $(\omega_i^{1/2}w_i)_i$, so it holds for all positive weights. When every $\omega_i\ge1$, its left-hand side is at least the left-hand side of~\eqref{eq:weighted}, because $\Phi$ is monotone and $\omega_i^p\ge\omega_i$. So the two versions are comparable in that range, and Theorem~\ref{thm:weighted} shows that~\eqref{eq:weighted} survives one weight below $1$ as long as it is compensated by all the others.
\end{remark}

\section{More than two vectors}\label{sec:more}

The proof in Section~\ref{sec:proof} uses only the Loewner inequality~\eqref{eq:gram}, and the same argument works for $k$ vectors with $k\times k$ Gram matrices. Johnston and Sababheh obtained the same statement independently \cite[Theorem~3.1]{JS}.

\begin{proposition}\label{prop:gram}
Let $k\ge2$ and let $v^{(1)},\dots,v^{(k)}\in[0,\infty)^n$. If $p\in\N\cup[k,\infty)$, then
\[
\Gram\bigl(v^{(1)},\dots,v^{(k)}\bigr)^{\had p}\succeq\Gram\bigl((v^{(1)})^p,\dots,(v^{(k)})^p\bigr).
\]
If $p>0$ and $p\notin\N\cup[k,\infty)$, this fails for some choice of vectors with $n=2$.
\end{proposition}

\begin{proof}
Let $x_i=(v_i^{(1)},\dots,v_i^{(k)})\in[0,\infty)^k$ and $A_i=x_ix_i^{\mathsf T}$. Then $\sum_iA_i$ is the Gram matrix of the $v^{(r)}$, and $\sum_iA_i^{\had p}$ is the Gram matrix of the $(v^{(r)})^p$, because the $(r,s)$ entry of $A_i^{\had p}$ is $(v_i^{(r)}v_i^{(s)})^p$. For $p\in\N\cup[k,\infty)$ the claim follows from~\cite[Theorem~5.1]{GKR15} by induction on the number of summands, as in~\eqref{eq:telescope}. For the converse, the same theorem states that for other $p$ superadditivity already fails for two rank-one matrices with nonnegative entries \cite[Theorem~5.1]{GKR15}, see also~\cite[Theorem~2.6]{GKR17}. A rank-one positive semidefinite matrix with nonnegative entries has the form $xx^{\mathsf T}$ with $x\in[0,\infty)^k$, so these two matrices are $A_1$ and $A_2$ for suitable vectors with $n=2$.
\end{proof}

For $k=2$, applying $\Phi$ to Proposition~\ref{prop:gram} recovers Theorem~\ref{thm:main}. Any other functional that is monotone on positive semidefinite matrices gives a scalar inequality in the same way. For instance, the determinant is monotone on positive semidefinite matrices, and for $k=2$ it gives
\[
\|v^p\|^2\|w^p\|^2-\ip{v^p}{w^p}^2\le\|v\|^{2p}\|w\|^{2p}-\ip vw^{2p}\qquad(p\ge2),
\]
which compares the squared area of the parallelogram spanned by $v^p$ and $w^p$ with the quantity $\|v\|^{2p}\|w\|^{2p}-\ip vw^{2p}$. Proposition~\ref{prop:gram} is not part of the Lean development.

\section{Formal verification}\label{sec:lean}

The development~\cite{Repo} is written in Lean~4~\cite{Lean}. It uses Lean \texttt{v4.35.0-rc1} and a pinned version of Mathlib~\cite{Mathlib}. The table lists the main declarations.

\begin{center}
\small
\begin{tabular}{@{}p{0.47\textwidth}p{0.47\textwidth}@{}}
\toprule
Result & Lean declaration \\
\midrule
Lemma~\ref{lem:super} & \texttt{G\_psd} \\
Lemma~\ref{lem:strict} & \texttt{G\_lt\_sqrt} \\
Theorem~\ref{thm:main} & \texttt{generalized\_cauchy\_schwarz}, \texttt{main\_sum} \\
Conjecture~\ref{conj:JPTV} & \texttt{conjecture\_5\_1\_true} \\
Theorem~\ref{thm:eq} & \texttt{equality\_iff\_of\_two\_lt}, \texttt{eq\_iff\_of\_two\_lt} \\
Theorem~\ref{thm:eq2} & \texttt{equality\_iff\_two}, \texttt{eq\_iff\_two} \\
Theorem~\ref{thm:weighted} & \texttt{weighted\_iff} \\
\bottomrule
\end{tabular}
\end{center}

The statements \texttt{generalized\_cauchy\_schwarz}, \texttt{equality\_iff\_of\_two\_lt} and \texttt{equality\_iff\_two} use the norm and inner product of \texttt{EuclideanSpace $\mathbb{R}$ (Fin n)} and the real power \texttt{Real.rpow}. The other statements write every norm and inner product as a finite sum. Linear dependence is expressed by the vanishing of the $2\times2$ minors $v_iw_j-v_jw_i$. The proposition \texttt{Conjecture\_5\_1} states Conjecture~\ref{conj:JPTV} with $n\ge1$ and strictly positive entries, and the main theorem assumes less.

The development follows the proofs above with two differences. Lemma~\ref{lem:phi} enters only through part~(2), which is proved by elementary algebra, and the equality analysis in Lemma~\ref{lem:pair} uses an algebraic substitute for part~(1). The double integral~\eqref{eq:integral} is written as an iterated interval integral. The script \texttt{scripts/check.sh} in the repository builds the project, fails on any \texttt{sorry}, \texttt{native\_decide} or declared axiom, and prints the axioms of every main declaration. Each of them depends only on \texttt{propext}, \texttt{Classical.choice} and \texttt{Quot.sound}. The repository also contains a short script that tests the statements numerically.

\section{Open questions}\label{sec:open}

The question of stability is now largely settled. Johnston and Sababheh proved the conjectured sharp upper bound for the gap between the two sides of~\eqref{eq:main} \cite[Theorem~5.3]{JS}, and they gave a lower bound that is positive away from the equality cases \cite[Theorem~4.1 and Corollary~4.3]{JS}. A natural next step is to formalise these bounds in Lean as well.

The first remaining question concerns real vectors with entries of both signs. For integer $p$ the inequality of~\cite{JPTV} holds with absolute values around the inner products. For non-integer $p$ the vectors $v^p$ are not defined, and the natural replacement $(\operatorname{sign}(v_i)|v_i|^p)_i$ leads to a different question.

The second is whether the weighted characterisation of Theorem~\ref{thm:weighted} has an analogue for general measures, where the condition $\omega_i\omega_j\ge1$ would constrain the mass of pairs of atoms.

\section*{Acknowledgements}
The problem is listed as MathDB~369283 on the Principia Math project (\url{https://principia-math.com}), and the first informal proof of Theorem~\ref{thm:main}, through the inequality $S_p\preceq T_p$, came from that project. The author thanks Nathaniel Johnston, Sarah Plosker, Charles Torrance and Luis Varona, whose paper raised the question, and Nathaniel Johnston for telling the author about~\cite{JS}.

\section*{Declaration on the use of AI tools}
The first informal proof of Theorem~\ref{thm:main} came from the automated system of the Principia Math project. The author used Claude (Anthropic) to help find the equality cases and the weighted characterisation, to write the Lean code and to prepare the manuscript. The author checked all the mathematics and is responsible for the content of this paper. The main results are also checked by the Lean~4 compiler, independently of how they were found.


\begin{thebibliography}{99}
\bibitem{FH} C.~H.~FitzGerald and R.~A.~Horn, \emph{On fractional Hadamard powers of positive definite matrices}, J. Math. Anal. Appl. \textbf{61} (1977), pages 633 to 642. doi:10.1016/0022-247X(77)90167-6.
\bibitem{GKR15} D.~Guillot, A.~Khare and B.~Rajaratnam, \emph{Complete characterization of Hadamard powers preserving Loewner positivity, monotonicity, and convexity}, J. Math. Anal. Appl. \textbf{425} (2015), pages 489 to 507. doi:10.1016/j.jmaa.2014.12.048. arXiv:1311.1581.
\bibitem{GKR17} D.~Guillot, A.~Khare and B.~Rajaratnam, \emph{The critical exponent: a novel graph invariant}, S\'em. Lothar. Combin. \textbf{78B} (2017), Article~62. Extended abstract of arXiv:1504.04069. arXiv:1802.06976.
\bibitem{Joh18} N.~Johnston, \emph{A strengthening of the Cauchy--Schwarz inequality}, MathOverflow question 301844, 2018. \url{https://mathoverflow.net/q/301844}.
\bibitem{JM19} N.~Johnston and O.~MacLean, \emph{Pairwise completely positive matrices and conjugate local diagonal unitary invariant quantum states}, Electron. J. Linear Algebra \textbf{35} (2019), pages 156 to 180. doi:10.13001/1081-3810.3842.
\bibitem{JPTV} N.~Johnston, S.~Plosker, C.~Torrance and L.~M.~B.~Varona, \emph{Generalizing the Cauchy--Schwarz inequality: Hadamard powers and tensor products}, Linear Multilinear Algebra \textbf{74} (2026), pages 1779 to 1798. doi:10.1080/03081087.2026.2707240. arXiv:2507.10327.
\bibitem{JS} N.~Johnston and M.~Sababheh, \emph{Hadamard powers of Gram matrices and generalized Cauchy--Schwarz inequalities}, preprint, 2026. arXiv:2610.12063.
\bibitem{Mathlib} The mathlib Community, \emph{The Lean mathematical library}, in Proceedings of the 9th ACM SIGPLAN International Conference on Certified Programs and Proofs (CPP 2020), pages 367 to 381.
\bibitem{Lean} L.~de~Moura and S.~Ullrich, \emph{The Lean~4 theorem prover and programming language}, in Automated Deduction, CADE~28, Lecture Notes in Comput. Sci. \textbf{12699} (2021), pages 625 to 635.
\bibitem{Repo} P.~Gaur, \emph{Real-Power-Cauchy-Schwarz}, Lean~4 development, 2026. \url{https://github.com/pragyaangaur/Real-Power-Cauchy-Schwarz}.
\bibitem{Zen} P.~Gaur, \emph{A Cauchy--Schwarz inequality for real powers: proof, equality cases and weighted forms}, Zenodo, 8 October 2026. doi:10.5281/zenodo.23237507.
\end{thebibliography}
\end{document}